\documentclass[12pt, 14paper,reqno]{amsart}
\usepackage{amsmath,amsfonts,amssymb}
\usepackage{mathrsfs}
\usepackage{xcolor}

\usepackage{longtable}
\usepackage[breaklinks]{hyperref}
\usepackage{graphicx}
\makeatletter
\@namedef{subjclassname@2020}{%
  \textup{2020} Mathematics Subject Classification}
\makeatother

\theoremstyle{plain}
\newtheorem{thm}{Theorem}[section]
\newtheorem{lem}{Lemma}[section]

\newtheorem{prop}{Proposition}[section]
\newtheorem{q}{Question}[section]

\newtheorem{thma}{Theorem}

\theoremstyle{proof}
\numberwithin{equation}{section}

\begin{document}
\title[On a  problem related to Terai's conjecture]{On a  problem related to Terai's conjecture}
\author{Azizul Hoque and Jyotishman Kalita}
\address{AH @Department of Mathematics, Gauhati University, Guwahati-781014, Assam, India.}
\email{azizul@gauhati.ac.in; ahoque.ms@gmail.com}
\address{JK @Department of Mathematics, Gauhati University, Guwahati-781014, Assam, India.}
\email{jyotishmankalita2016@gmail.com}

\maketitle

\begin{abstract}
Along the lines of Terai's conjecture [Proc. Japan Acad. Ser. A,  Math. Sci. {\bf 70} (1994),  22--26], we study the problem of determining the positive integer solutions of  the purely exponential Diophantine equation $a^x+b^y=c^z$ for fixed relatively prime positive integers  $a, b$ and $c$ satisfying  $\min\{a, b,c\}>1$ and  $a+b=c^2$. Indeed, we prove that $( x, y,z) = (1, 1, 2)$ is the only positive integer solution of purely exponential Diophantine equation $(n^2 - 3n + 1)^x+n^y=(n -1)^z$ for any positive integer $n\geq 4$. 
\end{abstract}

\section{Introduction} 
Let $a, b$ and $c$ be fixed relatively prime positive integers with $\min\{a, b, c\}>1$. The purely exponential Diophantine equation,
 \begin{equation}\label{eqi1}
  a^{x} + b^{y} = c^{z}
 \end{equation}
has been studied by many authors over the years. In 1933, Mahler \cite{MA1933} proved that \eqref{eqi1} has only finitely many positive integer solutions $(x, y, z)$ by using $p$-adic analogue of the Thue--Siegel method. However, his method is ineffective in the sense that it does not provide bounds for the size of possible solutions. Later, Gel'fond \cite{GE1940} improved this result by providing an effective result for integer solutions of \eqref{eqi1}. Baker’s theory played an important role in his method. When $a, b$ and $ c$ are distinct primes up to $17$,  the complete solutions of \eqref{eqi1}  were determined by some authors (see, \cite{HA1976, LSS2019}) using elementary number theoretic methods such as congruences, the Jacobi symbol, and standard divisibility arguments in algebraic number theory involving ideals in quadratic (or cubic) number fields.

When $(a, b, c)$ is a primitive Pythagorean triple, that is, relatively prime positive integers satisfying $a^2 + b^2 = c^2$, \eqref{eqi1} has been considered in detail over the last few decades. Indeed, Je\'smanowicz \cite{JE1956} conjectured that if $(a, b, c)$ is a primitive Pythagorean  triple, then $ (x, y, z) = (2, 2, 2)$ is the unique positive integer solution of \eqref{eqi1}. It is noted that some more interesting conjectures related to the positive integer solutions of \eqref{eqi1} were proposed and studied over the decades. One of the such conjectures is an extension of Je\'smanowicz' conjecture, which was proposed by Terai \cite{TE1994}. It states that if $a, b, c, p, q, r\geq 2$ are fixed positive integers satisfying $a^p + b^q = c^r$  and $\gcd(a,b)=1$, then \eqref{eqi1} has the only positive integer solution $(x,y,z) = (p,q,r)$. 
However, some authors (see, \cite{CA1999, LE2003II, MI2011, TE1999}) obtained exceptional cases of this conjecture in between $1999$ and $2011$. These exceptional cases are listed explicitly in \cite{MI2010, SDCT2017}. 
The above conjectures have been studied by many authors, and they are proven to be true in many special cases. Nevertheless, these conjectures are still unresolved. We refer the papers \cite{GH2022, KMS2018, KLS2020, LE2003, LS2020, MI2013,  MP2024, MP2024II, SS2016, YF2022} and a beautiful survey \cite{LSS2019} to the readers for detailed information on these conjectures. 

Note that Terai imposed the condition $\min\{x, y, z\}>1$ in his conjecture, which motivates us to ask the following question:

{\it Can we allow some of these exponents to be $1$?}

 More precisely, we ask: 
\begin{q}\label{q1} Let $\mathcal{S}=\{(2,7,3), (7,2,3), (3, 13, 4), (13, 3, 4)\}$. 
Let $a, b$ and $c$ be fixed relatively prime integers greater than $1$ such that $a+b=c^2$ and $(a,b,c)\not\in\mathcal{S}$. Are there any positive integer solutions to \eqref{eqi1} other than $(x, y, z)=(1,1,2)$?
\end{q}
With a modicum of computation, we find the following:
\begin{eqnarray}\label{eqse}
2^1+7^1=3^2,\nonumber\\
2^5+7^2=3^4,\nonumber\\
7^1+2^1=3^2,\nonumber\\
7^2+2^5=3^4,\nonumber\\
3^1+13^1=4^2,\\
3^5+13^1=4^4,\nonumber\\
13^1+3^1=4^2,\nonumber\\
13^1+3^5=4^4.\nonumber
\end{eqnarray}
Based on the above observation, we add one more question.
\begin{q}\label{q2} Let $\mathcal{S}$ be as in Question \ref{q1}. If $a, b$ and $c$ are fixed relatively prime integers greater than $1$ such that $a+b=c^2$ and $(a,b,c)\in\mathcal{S}$. Are there any positive integer solutions to \eqref{eqi1}, except the solutions given by \eqref{eqse}.
\end{q}

In this paper, we study the above problem (Question \ref{q1}) for the exponential Diophantine equation, 
\begin{equation}\label{eqi2}
  (n^2 - 3n + 1)^x + n^y = (n -1)^z,    
 \end{equation}
where $n\geq 4$ is an integer.  More precisely, we prove:
  \begin{thm}\label{thm}
If $n\geq4$ is an integer, then \eqref{eqi2} 
has no positive integer solution,  except for $(x, y, z) = (1, 1, 2)$.
 \end{thm}
 We use a deep result concerning an upper bound  on the linear forms in two $m$-adic logarithms due to Bugeaud \cite{BU2002} in combination with elementary methods and computer search through \texttt{Magma} \cite{BCP1997}.
 
 In Theorem \ref{thm}, we exclude the cases $n = 1, 2$ just for preserving the exponent in the expression on right side. Indeed, the term $n^2-3n+1$ becomes negative that breaches the formulation of \eqref{eqi1}. On the other hand, when $n=3$,  \eqref{eqi2} reduces to the Catalan's equation, 
$$ 2^{z} -3^{y}  = 1.$$ 
By the celebrated Catalan-Mih\v{a}ilescu  theorem \cite{MI2004}, the above equation has no positive integer solution when $y,z>1$. Nevertheless, it is easy to see that above equation has  the only positive integer solution $(y, z) = (1, 2)$.

\section{Some key lemmas} 
We need a classical result of Bugeaud \cite{BU2002} on an upper bound for linear forms in two  $\ell$-adic logarithms. Before stating the result, let us fix some notations. Let $\ell > 1$ be an integer and write $\ell=p_1^{k_1}p_2^{k_2}\cdots p_t^{k_t}$, where $ p_1 <p_2<\cdots < p_t$ are distinct prime numbers and the $k_i$’s are positive integers.  Note that given a prime number $p$, the $p$-adic valuation of a non-zero integer $x$, denoted by $v_p(x)$, is the greatest non-negative integer $v$ such that $p^v$ divides $x$. Analogously,  the $\ell$-adic valuation of $x$, which we denote by $v_\ell(x)$, to be the greatest non-negative integer $v$ such that $\ell^v$ divides $x$.  For the non-zero rational numbers, $x_1/y_1$ and $x_2/y_2$ satisfying $x_1/y_1\ne \pm 1$, we define
$$\Lambda=\left(\frac{x_1}{y_1}\right)^{b_1}-\left(\frac{x_2}{y_2}\right)^{b_2},$$
where $b_1$ and $b_2$ are positive integers. In \cite{BU2002}, Bugeaud gave an upper bound for the $\ell$-adic valuation of $\Lambda$ provided $v_{p_i}(x_1/y_1)=v_{p_i}(x_2/y_2)=0$ for all $1\leq i\leq t$. Note that  his method is applicable only if there exists a positive integer $g$ which is coprime with $p_1, p_2,\ldots, p_t$ such that for all prime $p_i$, 
\begin{equation}\label{eqBU1}
v_{p_i}\left(\left( \frac{x_1}{y_1}\right)^g-1\right)\geq k_i, ~~~ v_{p_i}\left(\left( \frac{x_2}{y_2}\right)^g-1\right)\geq 1,~~ 1\leq i\leq t, 
\end{equation}
and
\begin{equation}\label{eqBU2}
v_2\left(\left( \frac{x_1}{y_1}\right)^g-1\right)\geq 2, ~~~ v_2\left(\left( \frac{x_2}{y_2}\right)^g-1\right)\geq 2,~~ \text{ if } 2\mid \ell. 
\end{equation}

\begin{thma}[{\cite[Theorem 2]{BU2002}}]\label{thmaBU} With the notations as above, we assume that  $A_{1}>1$ and $A_{2}>1$ are real numbers such that 
 $$\log{A_i} \geq \max\lbrace \log |x_i|,\log |y_i|,\log \ell \rbrace, ~~~i = 1,2,$$ 
 and set
$$b'= \frac{b_1}{\log A_2} + \frac{b_2}{\log A_1}.$$
Further, assume that $x_1/y_1$ and $x_2/y_2$ are multiplicatively independent, and $\ell, b_1$ and $ b_2$ are relatively prime. Then under the hypotheses \eqref{eqBU1} and \eqref{eqBU2}, we have the upper estimate:
$$v_\ell(\Lambda) \leq \frac{53.6g}{(\log \ell)^{4}}(\max \lbrace \log b' + \log{\log \ell} + 0.64, 4\log \ell \rbrace)^2 \log A_1 \log A_2.$$
\end{thma}

\begin{thma}[{\cite[Catalan-Mih\v{a}ilescu Theorem]{MI2004}}] \label{thmaCM}
The only solution in positive integers of the equation,
$$
x^a-y^b=1, ~~a,b,x,y>1,$$
 is $(x,a,y,b)=(3,2,2,3)$.
 \end{thma}
The following lemma can be deduced from \cite[Theorem 2.1]{CHS2021} by putting $\ell=m=0$. 
\begin{lem}\label{lemCHS}
All the positive integer solutions of the Diophantine equation, 
 $$ X^2 + 2^k = Y^n, ~~\gcd(2X, Y) = 1,~ n \geq 3 $$  
 are given by $$(X, Y, k, n) = (5, 3, 1, 3), (7, 3, 5, 4), (11, 5, 2, 3).$$ 
\end{lem}

\begin{lem}[{\cite[Theorem 1]{BMS2006}}]\label{lemFib} Let $F_n$ be the $n$-th term of the Fibonacci sequence defined by
$$F_0=0, F_1=1\text{ and } F_{n+2}=F_{n+1}+F_n\text{ for } n\geq 0.$$
The only perfect powers in this sequence are $F_0=0, F_1 =1, F_2 = 1, F_6 = 8$ and $F_{12} = 144$.
\end{lem}

We now consider the Diophantine equation
\begin{equation}\label{eqBU}
D_1X^2+D_2Y^2=k^Z,  ~ \gcd(X, Y)=1,~ Z \geq 1,~ X,Y,Z \in \mathbb{Z},
\end{equation}
where $D_1, D_2$ and $k$ are fixed positive integers such that $\min\{D_1, D_2, k\}>1$ and $\gcd(D_1,D_2)$ $=\gcd(k, 2D_1D_2)=1$.  The following lemma follows from \cite[Lemmas 1 and 6]{LE1995}. 
\begin{lem}\label{lemLE}
If $(X, Y,Z)$ is a fixed solution of \eqref{eqBU}, then there exists a unique positive integer $g$ such that
$$g=D_1uX+D_2vY,~~~0<g<k,$$
where $u$ and $v$ are integers satisfying $uX-vY=1$. Moreover, $D_1X\equiv -gY\pmod k$. 
\end{lem}
The positive integer $g$ defined in Lemma \ref{lemLE} is called the \textit{characteristic number} of the solution $(X, Y, Z)$ and we write it as $\langle X, Y, Z \rangle$. The next lemma     follows from \cite[Theorems 1 and 2]{LE1995} and \cite[Theorem 2]{BS2001} (see also \cite[Lemmas 2.2 and 2.3]{FL2022}). 
\begin{lem}\label{lemBU} Given a fixed characteristic number $g$, let $S(g)$ be the set of all solutions $(X,Y,Z)$ of \eqref{eqBU} with $\langle X,Y,Z\rangle \equiv  \pm g \pmod k$. Then $S(g)$ has a unique solution $(X_1, Y_1, Z_1)$ satisfying $X_1 \geq  1, Y_1\geq  1$ and $Z_1 \leq  Z$, where $Z$ runs through all solutions $(X,Y, Z)$ of $S(g)$. The solution $(X_1,Y_1, Z_1)$ is called the \textit{least solution} of $S(g)$. Every element $(X,Y, Z)$ of $S(g)$ can be expressed as 
$$Z=Z_1t,~ 2\nmid t, ~t\in \mathbb{N},$$
$$X\sqrt{D_1} +Y\sqrt{-D_2} =\lambda_1\left(X_1\sqrt{D_1} +\lambda_2 Y_1\sqrt{-D_2}\right)^t,~~\lambda_1, \lambda_2\in \{-1, 1\}.$$
Further, for any solution $(X,Y,Z)\in S(g)$ satisfying $X \geq 1$ and $Y = 1$, we have $Y_1 = 1$, and  if $(X, Z)\ne (X_1, Z_1)$, then one of the following conditions is satisfied:
\begin{itemize}
\item[(i)] $D_1X_1^2 = \frac{1}{4}(k^{Z_1} \pm 1), D_2 = \frac{1}{4}(3k^{Z_1} \mp 1), (X,Z)=(X_1| D_1X_1^2 -3D_2 |,3Z_1)$.
\item[(ii)] $D_1X_1^2 = \frac{1}{4}F_{3r+3\varepsilon}, D_2 =\frac{1}{4}L_{3r} ,k^{Z_1} = F_{3r+\varepsilon},( X,Z) = (X_1|D_1^2X_1^4 - 10D_1 D_2 X_1^2 + 5D_2|, 5Z_1)$, where $r$ is a positive integer, $\varepsilon\in  \{1, -1\}$, and $ F_r$ and $L_r$ are the $r$-th Fibonacci number and Lucas number, respectively.
\end{itemize}
 \end{lem}

\section{Proof of Theorem \ref{thm}}
The proof proceeds through a series of propositions and lemmas. Note that it is easy to see that $z$ is even by reading \eqref{eqi2} modulo $n$.  We first consider $n$ to be an even positive integer, and we prove the following proposition. 
 
 \begin{prop}\label{propp1}
If $n\geq 4$ is an even integer, then \eqref{eqi2} has only the positive integer solution $(x, y, z) = (1, 1, 2)$. 
 \end{prop}
 
 \begin{proof} We write $n = 2m$ for some positive integer $m \geq 2 $.  Then \eqref{eqi2} can be rewritten as
 \begin{equation}\label{eqp1}
  (4m^{2} - 6m + 1)^{x} +(2m )^{y} = (2m -1)^{z}.
 \end{equation}
We first consider $y=1$. Then \eqref{eqp1} can be written as, 
 \begin{equation}\label{eqp1-0}
  (4m^2-6m+1)^x +2m  = (2m -1)^z.
 \end{equation}
 We now read \eqref{eqp1-0} modulo $4m^2$ to get 
$$ 1-6mx+2m\equiv 1-2mz \pmod {4m^2},$$
 which implies that
 $$ 1+z-3x\equiv 0 \pmod {2m}.$$
This confirms that $x$ is odd since $z$ is even.

We now consider $(x,z)\ne (1,2)$. Then by \eqref{eqp1-0},  $(X, Y, Z)=\left( (4m^2-6m+1)^{\frac{x-1}{2}}, 1, z\right)$ is a solution of \eqref{eqBU} when $(D_1,D_2,k)=(4m^2-6m+1, 2m, 2m-1)$. Assume that $g=\langle (4m^2-6m+1)^{\frac{x-1}{2}}, 1, z\rangle $. Then by Lemma \ref{lemLE}, $g$ satisfies 
\begin{equation}\label{eqls1}
(-1)^{\frac{x+1}{2}}\equiv D_1X\equiv -gY\equiv -g\pmod {(2m-1)}.
\end{equation}

As $(X_1, Y_1, Z_1)=(1,1,2)$ is a solution of \eqref{eqBU} in this set up, we assume that $g_0=\langle 1,1,2\rangle$. Then by Lemma \ref{lemLE}, $g_0$ satisfies 
\begin{equation}\label{eqls2}
-1\equiv D_1X_1\equiv -gY_1\equiv -g_0\pmod {(2m-1)}.
\end{equation}
Since $Z=z\geq 2$, $(X_1, Y_1, Z_1)=(1,1,2)$ is the least solution in $S(g_0)$ for any solution $(X, Y,Z)$ of \eqref{eqBU} with $(D_1,D_2,k)=(4m^2-6m+1, 2m, 2m-1)$. By \eqref{eqls1} and \eqref{eqls2}, we have $g\equiv \pm g_0\pmod{(2m-1)}$, and hence the solution $(X, Y,Z)=\left( (4m^2-6m+1)^{\frac{x-1}{2}}, 1, z\right)$ belongs to $S(g_0)$. Therefore one of (i) and (ii) in Lemma \ref{lemBU} is satisfied. 

However, $D_1X_1^2=\frac{1}{4}(k^{Z_1}\pm 1)$, that is, $16m^2-24m+4=(2m-1)^{Z_1}\pm 1$, which implies that $4\equiv (-1)^{Z_1}\pm 1\pmod m$. This gives us $m\in \{2,3,4,6\}$ as $m\geq 2$. But, none of these values satisfies $D_2 = \frac{1}{4}(3k^{Z_1} \mp1)$, that is, $8m=3(2m-1)^{Z_1}\mp1$. This confirms that (i) in Lemma \ref{lemBU} is not satisfied. 

Further, $k^{Z_1} = F_{3r+\varepsilon}$, that is, $(2m-1)^{Z_1}=F_{3r+\varepsilon}$. Then by Lemma \ref{lemFib}, $2m-1=0,1,2,12$, which are not possible. Hence (ii) in Lemma \ref{lemBU} is not satisfied. This leads to a contradiction. Therefore, $(x,y,z)=(1,1,2)$ is the only positive integer solution of \eqref{eqp1}.

We now consider  $ y \geq 2$. In this case, we read \eqref{eqp1} modulo $4m^2$ to arrive at 
$$ 1 - 6mx \equiv 1 - 2mz \pmod{4m^{2}},$$
since $z$ is even. This further implies that $z - 3x \equiv 0 \pmod {2m}$, which confirms that $x$ is also even.

 We now write $ x = 2x_1$  and $z=2z_1$ for some positive integers $x_1$ and $z_1$. Then \eqref{eqp1} can be rewritten as 
 $$(4m^{2} - 6m + 1)^{2x_{1}} +(2m )^{y} = (2m -1)^{2z_{1}},$$
which can be factorized as follows:  
  \begin{equation}\label{eqp2}
  \left((2m -1)^{z_{1}}-(4m^{2} - 6m + 1)^{x_{1}}\right)\left( (2m -1)^{z_{1}}+(4m^{2} - 6m + 1)^{x_{1}}\right)  = (2m)^{y}.
   \end{equation}
If $z_1$ is also even, then 
$$  (2m -1)^{z_1} + (4m^2 - 6m + 1)^{x_1} \equiv 2 -2m(z_1 - 3x_1)\pmod {4m^2},$$
and hence $$ \gcd \left(\frac{(2m -1)^{z_1} + (4m^2 - 6m + 1)^{x_1}}{2}, m \right)= 1. $$
Using this fact, we obtain from \eqref{eqp2} that  $$\left((2m -1)^{z_{1}} + (4m^{2} - 6m + 1)^{x_{1}}\right) \mid 2^{y-1},$$
and thus using  \eqref{eqp1}, we have
$$ (2m)^{y} < (2m -1)^{z} = (2m -1)^{2z_{1}} < (2^{y-1})^2<2^{2y}<(2m)^{2y}.$$ This is not possible, and therefore $z_1$ must be odd. Then
\begin{equation}\label{eqp3}
(2m -1)^{z_{1}} + (4m^{2} - 6m + 1)^{x_{1}} \equiv 2m(z_{1} - 3x_{1}) \pmod{4m^{2}}
\end{equation}
and  
\begin{equation}\label{eqp4}
(2m -1)^{z_{1}} - (4m^{2} - 6m + 1)^{x_{1}} \equiv -2 + 2m(z_{1} + 3x_{1}) \pmod{4m^{2}}.
\end{equation}
We see from \eqref{eqp4} that
\begin{equation}\label{eqd1}
 \gcd \left( \frac{(2m -1)^{z_{1}}- (4m^{2} - 6m + 1)^{x_{1}}}{2}, m\right) = 1.
 \end{equation}
If $x_1$ is odd then both $z_{1} \pm 3x_{1}$ are even, and we also get,
 $$
    \gcd \left( \frac{(2m -1)^{z_{1}}- (4m^{2} - 6m + 1)^{x_{1}}}{2}, 2\right) = 1. 
 $$
 Therefore from \eqref{eqp2}, we obtain
$$   (2m -1)^{z_{1}} + (4m^{2} - 6m + 1)^{x_{1}} = 2^{y-1}m^{y} $$
and 
$$   (2m -1)^{z_{1}} - (4m^{2} - 6m + 1)^{x_{1}} = 2.$$
Adding the above two equations, we get  
\begin{equation}\label{eqp5}   
(2m -1)^{z_{1}} = 2^{y-2}m^{y} + 1.
\end{equation}
If $y\geq 3$, then by reading \eqref{eqp5}  modulo $2m$, we see that it is not possible. Further for $y=2$, we get $(2m -1)^{z_{1}} = m^2 + 1<(2m-1)^2$, which give $z_1=1$. Thus $2m-1=m^2+1$, that is, $(m-1)^2=-1$, which is not possible. Therefore, $x_1$ must be even, and thus both $z_1 \pm 3mx_1$ are odd. 

In this case, if $m$ is even then utilizing \eqref{eqp4}, we have \eqref{eqd1} and \eqref{eqp5}. Therefore by the similar argument as above, we see that there is no solutions. Therefore  $m$ must be odd. By \eqref{eqp3}, we have 
$$\gcd\left( \frac{(2m -1)^{z_{1}}+(4m^{2} - 6m + 1)^{x_{1}} }{2}, 2\right)=1$$
 and thus \eqref{eqp2} gives us 
 $$(2m -1)^{z_{1}}+(4m^{2} - 6m + 1)^{x_{1}} = 2m^{y}$$ and  
  $$(2m -1)^{z_{1}}-(4m^{2} - 6m + 1)^{x_{1}} = 2^{y-1}.$$
Subtracting the second one from the first one, we get  
\begin{equation}\label{eqp6}
((4m^{2} - 6m + 1)^{\frac{x_{1}}{2}})^{2} + 2^{y-2} = m^{y}.
\end{equation}
When $ y =2$, \eqref{eqp6} becomes,
$$m^2-(4m^{2} - 6m + 1)^{x_1}=1.$$
It is easy to verify that $m=1$ is not possible. Further, using Theorem \ref{thmaCM} we get $m=3$ and $4m^{2} - 6m + 1=2$, which are not possible.

In the case $ y \geq 3$, we can conclude by Lemma \ref{lemCHS} that \eqref{eqp6} has no solutions. 
 \end{proof}
 Before proceeding further, we prove the following lemma. 
 \begin{lem}\label{lemp1}
 Let $n\geq 5$ be an odd integer. If $(x, y, z)$ is a positive integer solution of \eqref{eqi2} then both $x$ and $y$ are odd, and $x-y\equiv 0\pmod {2m}$, where $n=2m+1$. 
 \end{lem}
 \begin{proof} We put $n=2m+1$ for some positive integer $m$. Then \eqref{eqi2} becomes,
 \begin{equation}\label{eqp7}
   (4m^{2} - 2m - 1)^{x} + (2m + 1)^{y} = (2m)^{z}. 
   \end{equation} 
 Reading \eqref{eqp7} modulo $(2m)$, we get $ (-1)^x + 1 \equiv 0 \pmod{2m}$, and hence $x$ must be odd.
 
 Clearly, $z\geq 2$ and thus reading \eqref{eqp7} modulo $(2m)^2$, we have   
    $$(-1)^x(2m +1)^x + (2m +1)^y \equiv 0 \pmod{(2m)^2},$$   
  which implies that $y - x \equiv 0 \pmod{2m}$.  As $x$ is odd, $y$ is also odd. 
   \end{proof}
 
 \begin{prop}\label{propp2}
If $n\geq 5$ is an odd integer, then \eqref{eqi2} has only the positive integer solution $(x, y, z) = (1, 1, 2)$.
\end{prop}
  
 \begin{proof} We put $n=2m+1$. Then \eqref{eqi2} becomes \eqref{eqp7}, and reading it modulo $(2m+1)$, we see that  $z$ is even.  If $z = 2$ then the assertion is trivially true. Thus,  we may assume that $ z \geq 4$. 
 
 By Lemma \ref{lemp1}, $x$ is odd, and thus we can rewrite \eqref{eqp7} as 
 $$(2m + 1)^y-(-(4m^{2} - 2m - 1))^{x} = (2m)^{z}.$$
 We now apply Theorem \ref{thmaBU} to the above equation by setting $\ell=2m$. It is easy to verify by Lemma \ref{lemp1} that the hypotheses \eqref{eqBU1} and \eqref{eqBU2} of Theorem \ref{thmaBU} hold for $g=1$ when $x_1=2m+1,  x_2=-(4m^2 - 2m - 1)$ and $ y_1=y_2=1 $. Therefore by Theorem \ref{thmaBU},  we have
\begin{align}\label{eqp8}
  z \leq & \frac{53.6}{(\log (2m))^{4}}\left(\max \lbrace \log b' + \log{\log (2m)} + 0.64, 4\log (2m) \rbrace\right)^2 \nonumber
 \\   & \times \log A_1\log A_2,
  \end{align}
where  $$b'= \frac{y}{\log A_2} + \frac{x}{\log A_1}$$
and $A_1=2m+1, A_2=4m^2 - 2m - 1$.

We claim that $\max \lbrace \log b' + \log{\log (2m)} + 0.64, 4\log (2m) \rbrace=4\log (2m)$. In contrast, 
if $$\log b' + \log{\log (2m )} + 0.64 > 4\log (2m),$$ 
then 
\begin{equation}\label{eqp9}
L \left( \frac{1}{\log{(4m^2 - 2m - 1)}}+\frac{1}{\log{(2m + 1)}}  \right) \geq b^{\prime} > \frac{(2m)^{4}}{e^{0.64} \log{(2m)}},
\end{equation}
where $L=\max\{x, y\}$. We use \texttt{Magma} \cite{BCP1997} to see that the above inequality holds only when $ L> 4979 $ (as $m \geq 2$). 

Nonetheless, we see from \eqref{eqp7} that 
$$ x\frac{\log(4m^2 - 2m -1)}{\log{(2m)}} < z $$ and $$ y\frac{\log(2m + 1)}{\log{(2m)}} <   z .$$
As $m\geq 2$, $2m+1<4m^2-2m-1$ and hence 
$$  x\frac{\log(2m + 1)}{\log{(2m)}}<  x\frac{\log(4m^2 - 2m -1)}{\log{(2m)}} < z,$$
and thence we have $ L\left( \frac{\log(2m  + 1)}{\log{(2m)}}\right)  < z.$ 

We now combine this inequality with \eqref{eqp8} and \eqref{eqp9} to arrive at 
\begin{equation}\label{eqp10}
L  \leq 53.6 \left(\log L  + A(m) + 0.64\right)^{2}B(m),
\end{equation}
where $$A(m) = \log{\left(\frac{\log{2m}}{\log (2m + 1)} + \frac{\log(2m)}{\log(4m^2 - 2m - 1)}\right)}$$
and 
$$ B(m)= \frac{\log(4m^2 - 2m - 1)}{\left(\log{(2m)}\right)^{3}}.$$
It is easy to verify that for $ m \geq 2$, both $A(m)$ and $B(m)$ are decreasing. Further $A(m) \leq A(2) < 0.43$ and  $B(m) \leq B(2) < 0.34$, and thus \eqref{eqp10} gives us 
$$ L < 18(\log L+ 1.07) ^2.$$
This implies that  $ L <1198$, which is a contradiction. This proves of our claim.

Therefore, \eqref{eqp8} gives us  
$$ z < 53.6 \times 16 C(m), $$
where  $C(m) =\frac{\log(2m +1)\log(4m^2 -  2m - 1)}{\left(\log(2m)\right)^2}$.  
We see that  $C(m) < 2$ for all positive integers $m$, and thus  $ z < 1716$.  This further implies that  $y$ is also bounded, since $$ 0.95y < y\frac{\log(2m +1)}{\log{(2m)}} < z <1788.$$   Therefore, $ y < 1788$ for $ m \geq2.$

Analogously,  we use $$ 1.96x < \frac{x\log{(4m^2 - 2m - 1)}}{\log(2m)} < z < 1716$$ 
to get $x < 872$ for $ m \geq 2$. Thus, we arrive at the position where all $x$, $y$, and $z$ are bounded. 

Since both $x$ and $y$ are bounded, by Lemma \ref{lemp1}, $m$ is also bounded with $m<x/2<436$.  Finally, we verify with \texttt{Magma} \cite{BCP1997} that \eqref{eqp7} has no positive integer solutions other than $ (x, y, z) = (1, 1, 2)$ with these bounds.  
 \end{proof}
The proof of Theorem \ref{thm} follows from Propositions \ref{propp1} and \ref{propp2}. 

\section*{acknowledgements}
We would like to thank the referees for their careful reading and valuable remarks, which have improved the presentation of the paper.
The authors are grateful to Professor Kalyan Chakraborty for his valuable comments.
The authors acknowledge the grant  ANRF CRG grant No. CRG/2023/007323, Govt. of India.

\end{document}